\documentclass[11pt]{amsart}
\usepackage{amsmath,amssymb,amsthm}
\usepackage[margin=1.15in]{geometry}
\usepackage{booktabs,array}
\usepackage{comment}
\usepackage{graphicx}
\usepackage{tikz}
\usetikzlibrary{shapes.geometric}
\usepackage{hyperref}
\usepackage{microtype}
\usepackage{needspace}
\hypersetup{colorlinks=true,linkcolor=blue,citecolor=blue,urlcolor=blue,
  pdftitle={Quadratic triangulations of smooth reflexive polytopes},
  pdfauthor={Daniel Corey and Sam Payne}}
\newtheorem{theorem}{Theorem}[section]
\newtheorem{proposition}[theorem]{Proposition}
\newtheorem{lemma}[theorem]{Lemma}
\newtheorem{corollary}[theorem]{Corollary}
\newtheorem{definition}[theorem]{Definition}
\theoremstyle{definition}

\newtheorem{algorithm}[theorem]{Algorithm}

\numberwithin{equation}{section}
\newcommand{\R}{\mathbb R}
\newcommand{\Z}{\mathbb Z}

\newcommand{\kk}{\Bbbk}
\newcommand{\cT}{\mathcal T}

\DeclareMathOperator{\conv}{conv}
\DeclareMathOperator{\Vol}{Vol}

\newcommand{\numopen}{eleven}

\title[Quadratic triangulations]{Quadratic triangulations of smooth reflexive polytopes}
\author{Daniel Corey}
\address{Department of Mathematics, Embry-Riddle Aeronautical University, Daytona Beach, FL 32114}
\email{daniel.corey@erau.edu}
\author{Sam Payne}
\address{Department of Mathematics, University of Michigan, Ann Arbor, MI 48109}
\email{sdpayne@umich.edu}
\date{}

\begin{document}
\begin{abstract}
We prove that every smooth reflexive lattice polytope of dimension at most nine admits a regular unimodular flag triangulation. Hence each such polytope has the integer decomposition property, and its associated toric ideal has a squarefree quadratic initial ideal. The proof builds on geometric constructions and projection methods of Haase, Paffenholz, Piechnik, and Santos. In the remaining cases, we search for height functions whose initial ideals have no minimal cubic generators. For each quadratic triangulation we construct in dimension at most nine, we give an exact certificate that can be checked without repeating the search. We also classify the smooth reflexive polytopes of dimension ten and show that each has a regular unimodular triangulation and a toric ideal generated by quadrics.
\end{abstract}
\maketitle

\section{Introduction}\label{sec:introduction}

Oda asked whether every smooth lattice polytope has the integer decomposition property \cite{Oda}. For a smooth lattice polytope with this property, Sturmfels conjectured that its associated toric ideal is generated by quadrics and asked whether this ideal has a quadratic Gr\"obner basis \cite[Conjecture~13.19]{SturmfelsGB}. Computational efforts to find counterexamples to integer decomposition and quadratic generation go back to the early 2000s, as described in the survey of Bruns \cite{BrunsQuest}. Smooth reflexive polytopes have provided an important testing ground for these questions, particularly in the work of Haase and Paffenholz \cite{HPChimneys} and its continuation in \cite{HPPS}. We give affirmative answers to both questions for every smooth reflexive polytope of dimension at most nine, using Paffenholz's database \cite{PaffenholzFano}, based on the classification algorithm of \O bro~\cite{Oebro}. For every smooth reflexive polytope of dimension ten, we answer Oda's question affirmatively and confirm Sturmfels's conjecture.

Recall that a \emph{quadratic triangulation} of a lattice polytope is a triangulation that is regular, unimodular, and flag. Any lattice polytope with a unimodular triangulation has the integer decomposition property, and hence its semigroup ring is integrally closed. A smooth lattice polytope admits a quadratic triangulation if and only if its associated toric ideal has a quadratic Gr\"obner basis with squarefree leading monomials. In this case, its semigroup ring is Koszul \cite{ERT}.

\begin{theorem}\label{thm:main}
Every smooth reflexive lattice polytope of dimension at most nine admits a quadratic triangulation.
\end{theorem}

\noindent Using \O bro's algorithm, we also classify the smooth reflexive polytopes of dimension ten; there are $94{,}938{,}790$ of them, up to lattice isomorphism (Proposition~\ref{prop:classification}). We use this classification to prove the following result.

\begin{theorem}\label{thm:ten}
Every smooth reflexive lattice polytope of dimension ten admits a regular unimodular triangulation, and its associated toric ideal is generated by quadrics.
\end{theorem}

\noindent At the time of writing, we have constructed quadratic triangulations for all but \numopen{} of these polytopes. We do not know whether the other \numopen{}, listed in Section~\ref{sec:remaining}, admit them.

\begin{corollary}\label{cor:algebra}
Let $P$ be a smooth reflexive lattice polytope of dimension at most ten. Then $P$ has the integer decomposition property, its semigroup ring is integrally closed, and its associated toric ideal is generated by quadrics. If $P$ has dimension at most nine, then this ideal has a quadratic Gr\"obner basis with squarefree leading monomials, and the semigroup ring is Koszul.
\end{corollary}

\noindent By work of Piechnik \cite{Piechnik} and Haase and Paffenholz \cite{HPChimneys}, it was previously known that every smooth reflexive polytope of dimension less than or equal to five has a quadratic triangulation, along with all but two smooth reflexive polytopes in dimension six and all but sixteen in dimension seven, up to lattice isomorphism \cite[Table~3.1]{HPPS}.  Their work also showed the existence of regular unimodular triangulations for all smooth reflexive polytopes of dimension less than or equal to seven and the integer decomposition property for dimension less than or equal to eight.

We construct quadratic triangulations for the eighteen remaining cases in dimensions six and seven, as well as for all $749{,}892$ smooth reflexive polytopes, up to lattice isomorphism, in dimension eight and all $8{,}229{,}721$ in dimension nine. In particular, we settle the question of quadratic generation for the seven-dimensional smooth reflexive polytope singled out by Haase in the 2012 Oberwolfach report \cite[Problem~10]{OWRTriangulations}.

\medskip

Before discussing our methods of proof, we briefly mention a pleasant consequence in Gromov--Witten theory.  A smooth reflexive polytope $P$ determines a family of anticanonical Calabi--Yau hypersurfaces in the associated toric variety $X_P$ \cite{BatyrevMirror}. A regular unimodular triangulation of $P$ supplies the hypothesis needed to apply the degeneration formulas of Maulik and Ranganathan for the Gromov--Witten classes of smooth members of this family \cite[Theorem~A and Corollary~D]{MRTautological}.

\begin{corollary}\label{cor:calabi-yau}
Let $Y$ be a smooth anticanonical hypersurface in the complex toric variety $X_P$ defined by the normal fan of a smooth reflexive polytope $P$ of dimension at most ten. With insertions pulled back from the rational Chow ring of $X_P$, the Gromov--Witten classes of $Y$ lie in the tautological Chow ring of $\overline{\mathcal M}_{g,n}$. With arbitrary insertions in $H^*(Y,\mathbb Q)$, they are tautological in cohomology.
\end{corollary}

Many cases of Theorem~\ref{thm:main} are proved using the same arguments that worked in lower dimensions.  Indeed, three geometric constructions of Haase, Paffenholz, Piechnik, and Santos \cite{HPPS}, using type $A$ root systems, products, and chimneys, which we recall in Section~\ref{sec:structural}, account for roughly 90\% of the new cases in dimensions eight and nine. For most of the remaining cases we use their projection method to reduce the problem to finding a quadratic triangulation of a lower-dimensional polytope that refines a specified subdivision.

Two cases, however, resisted these methods altogether: the transportation polytopes $T(3,4)$ and $T(3,5)$, in dimensions six and eight, respectively. Here $T(r,s)$ is the polytope of nonnegative real $r \times s$ matrices with row sums $s$ and column sums $r$. Transportation polytopes are facet unimodular and hence have regular unimodular triangulations that refine their facet dicings. However, no such triangulation of $T(3,4)$ or $T(3,5)$ is flag. See Proposition~\ref{prop:dicing}. To search for quadratic triangulations directly, we use graphs associated to height functions on the set of lattice points $A$ in $P$. 

\begin{definition}\label{def:minimum-height-graph}
Let $h \colon A \to \mathbb Q$ be a height function. The \emph{minimum height graph} $G_h$ has vertex set $A$ and edges joining distinct points $a$ and $a'$ when $(a,a')$ has least total height $h(a) + h(a')$ among all unordered pairs with sum $a + a'$.
\end{definition}

\noindent If $h$ induces a regular unimodular triangulation of $P$, then $G_h$ is its edge graph. The idea of using the minimum height graph to search for quadratic triangulations is inspired by recent work on triangulations of matroid polytopes. See \cite[Theorem~3.1(1)]{BCLLM} and \cite[Definition~4.4]{DLFMR}. 

When a minimum height graph comes from a regular unimodular triangulation, one obstruction to being flag comes from triples of pairwise adjacent vertices that do not span a face.  The following definition generalizes the resulting counting invariant to arbitrary graphs with vertex set $A$, which will be important for our algorithms.

\begin{definition}\label{def:cubic-excess}
Let $G$ be any graph with vertex set $A$. For each $b \in A + A + A$, let $n_b(G)$ be the number of unordered triples of points of $A$, with repetitions allowed, that sum to $b$ and whose distinct entries form a clique of $G$. The \emph{cubic excess} of $G$ is
\[
e(G) = \sum_{b \in A + A + A} \max\{n_b(G) - 1, 0\}.
\]
\end{definition}

For every $h$ and $b \in A + A + A$, we have $n_b(G_h) \geq 1$. Indeed, in a triple of least total height with sum $b$, each pair minimizes height for its sum. If $h$ induces a regular unimodular triangulation of $P$, then $e(G_h)$ is the number of triples of pairwise adjacent vertices that do not span a face or, equivalently, the number of minimal cubic generators of the initial ideal $\operatorname{in}_h(I_P)$, where $I_P$ is the toric ideal of $P$. The following proposition, proved in Section~\ref{sec:cubic-criterion}, explains the role of cubic excess in the search for both counterexamples and quadratic triangulations.

\begin{proposition}\label{prop:smooth-zero-excess}
Let $P$ be a smooth lattice polytope, and let $h$ be a height function on its lattice points such that $e(G_h) = 0$. Then either the toric ideal $I_P$ is not generated by quadrics, or $h$ induces a quadratic triangulation of $P$, namely the clique complex of $G_h$.
\end{proposition}

\noindent In the first case, $P$ gives a negative answer to Oda's question if it lacks the integer decomposition property, and it is a counterexample to Sturmfels's conjecture otherwise. We search for minimum height graphs of cubic excess zero without constructing the subdivision induced by each height function. Varying the height of a lattice point $a$ can add or remove only edges of $G_h$ whose endpoints sum to $a + a'$ for some $a' \in A$. Similarly, to compute the change in cubic excess, one only needs to recount the triples of pairwise adjacent vertices containing an edge that was added or removed.

In most cases where we found a quadratic triangulation by searching for a minimum height graph of cubic excess zero, we did so after using the geometric methods of Haase, Paffenholz, Piechnik, and Santos~\cite{HPPS} to reduce to a smaller problem. For instance, in $803$ eight-dimensional cases, we projected to dimension three and then searched directly for a quadratic triangulation refining the subdivision induced by the projected faces. The largest of these, with $162{,}571$ lattice points, projected to a three-dimensional lattice polytope with $54$ lattice points. For each of these three-dimensional polytopes, we started with a height function given by squared distance from the origin, adjusted by a convex piecewise linear function to respect a prescribed subdivision refining the projected faces, and perturbed slightly to ensure genericity (Lemma~\ref{lem:initial-selection}). The search then reached a minimum height graph with cubic excess zero in at most seven moves in each of the $803$ cases.

\medskip

The two six-dimensional polytopes not covered by \cite[Table~3.1]{HPPS} are a flow polytope $R$ and the transportation polytope $T(3,4)$. The first projects to a five-dimensional polytope with $232$ lattice points, and the same search, starting from a height function of the same form, reached cubic excess zero there. For $T(3,4)$, no projection passes the test of Section~\ref{sec:projection}. We therefore searched directly for a minimum height graph of cubic excess zero on all $415$ lattice points. Starting from Berggren's construction of a unimodular triangulation \cite[Theorem~4.8]{BerggrenFraming}, which gives a minimum height graph of cubic excess $88$, a typical run reached cubic excess zero in about a hundred moves.

\medskip 

The hardest case of Theorem~\ref{thm:main} was $T(3,5)$. As with $T(3,4)$, no projection passes this test, and we searched directly on all $3{,}391$ lattice points, starting from Berggren's triangulation, which has cubic excess $11{,}949$. In some runs, varying one or a few heights at a time sufficed to reach cubic excess zero. However, the search depends on random choices, and in other runs it stalled.

When the search stalls, we compare $G_h$ with a second graph that need not come from a height function. We call a graph $G'$ with vertex set $A$ an \emph{auxiliary graph} if it has cubic excess zero, each point in $A + A$ is the sum of exactly one unordered pair of points of $A$, with repetitions allowed, whose distinct entries form a clique, and each point in $A + A + A$ is the sum of at least one such triple. The edge graph of every unimodular flag triangulation, regular or not, is an auxiliary graph. Throughout the search, each point in $A + A$ is also the sum of exactly one such pair for $G_h$, and we define the distance between $G'$ and $G_h$ to be the number of points in $A + A$ for which the two pairs differ. If the distance is zero, then $G_h = G'$ has cubic excess zero, and Proposition~\ref{prop:smooth-zero-excess} applies. This motivates a lexicographic search on pairs $(G_h, G')$, in which we seek to reduce the cubic excess of $G_h$ and, for a given $G_h$, the distance from $G'$ to $G_h$.

The auxiliary graph also allows a new approach. Instead of varying a few heights and observing how the minimum height graph changes, we use $G'$ to choose a collection of edges of $G_h$ to replace by edges of $G'$, so that each point in $A + A$ is still the sum of exactly one pair and the cubic excess decreases (Lemma~\ref{lem:component-transfer}). We then use linear programming to look for a height function, possibly differing from $h$ at many lattice points, whose minimum height graph is the resulting graph.

For $T(3,5)$, we use a Boolean satisfiability solver to find auxiliary graphs closer to $G_h$, and to look for replacements that $G'$ does not suggest. In two runs in which the search along rays stalled, these methods led to a minimum height graph of cubic excess zero. The supplementary data record such a graph, and we checked that it is the edge graph of a quadratic triangulation of $T(3,5)$ with $5{,}128{,}095$ maximal simplices. See
Section~\ref{sec:t53}.

\medskip

In dimension ten, the constructions of Section~\ref{sec:structural} account for roughly $93\%$ of the polytopes, and projection followed by the height search settles all but $158$ of the others. Three of these $158$ are flow polytopes for which we found no projection to dimension less than eight. For each of the three we found a height function $h$ with $e(G_h) = 0$. Proposition~\ref{prop:smooth-zero-excess} allows us to verify that these height functions induce quadratic triangulations without listing the maximal simplices. The largest of the three triangulations has $3{,}196{,}179{,}659$ maximal simplices. Further searches settle all but \numopen{} of the other $155$. For these \numopen{}, we prove quadratic generation and construct regular unimodular triangulations. See Section~\ref{sec:ten}.

\medskip

For each triangulation we constructed in dimension at most nine, the supplementary data include a certificate that can be checked without repeating the search. A certificate records either one of the constructions of Section~\ref{sec:structural}, or a sequence of projections as in Section~\ref{sec:projection} together with a quadratic triangulation of the last polytope in the sequence, or a graph on the lattice points and an integral height function. We call these structural, projection, and direct certificates, respectively. Each certificate can be checked in exact arithmetic; for a direct certificate, this amounts to computing determinants and a volume and checking linear inequalities (Proposition~\ref{prop:certificate}). In Section~\ref{sec:proof-main}, we explain how these certificates combine to prove Theorem~\ref{thm:main}. In Section~\ref{sec:proof-ten}, we describe the data for dimension ten and prove Theorem~\ref{thm:ten}.

\medskip

\noindent \textbf{Data and code.} The supplementary data for dimension at most nine consist of the certificates for all polytopes treated here, indexed by their identifiers in the classification \cite{PaffenholzFano} and accessed using polyDB \cite{Paf17}. They are available at
\begin{center}
{\small
\url{https://github.com/dcorey2814/quadratic-triangulations-smooth-reflexive-polytopes}
}
\end{center}
\noindent together with the programs that verify them.
The data for dimension ten, including the list of polytopes, are available at \url{https://doi.org/10.5281/zenodo.25702433}.
Verification uses only exact integer and rational arithmetic. The constructions of Section~\ref{sec:geometry}, the projection search, and an independent verification are implemented in Julia \cite{Julia} using OSCAR and polymake \cite{OSCARBook, Polymake, OSCAR}. The height search, the search on pairs, and the searches for $T(3,4)$ and $T(3,5)$ use separate programs in C and Python, which are included, with the SAT solver CaDiCaL~1.9.5 through PySAT~1.9 \cite{CaDiCaL,PySAT} and the linear programming solver HiGHS~1.15 \cite{HiGHS}. The programs for dimension ten, including our implementation of \O bro's algorithm, are in C, C++, and Python.

\medskip

\noindent \textbf{Acknowledgments.}
We thank Dhruv Ranganathan for enlightening discussions about the applications of regular unimodular triangulations of reflexive polytopes in Gromov--Witten theory.
The work of DC is supported in part by an AMS-Simons Research Enhancement Grant for Primarily Undergraduate Institution Faculty, and the work of SP is supported in part by NSF grant DMS--2542134 and a Simons Fellowship. 
The computations in dimensions eight and nine, and most of those in dimension ten, were carried out on the Vega high-performance computing cluster at Embry-Riddle Aeronautical University. We thank the ERAU HPC team for their support.

\medskip

\noindent \textbf{Use of AI.} 
 We used the AI tools ChatGPT (Astra, Codex, Sol) and Claude (Fable and Opus) to help plan our search for quadratic triangulations, especially for $T(3,5)$ and in dimension ten, to help write code, and in drafting and revising portions of this paper.

\section{Geometric constructions}\label{sec:geometry}

Let $M$ be a lattice of rank $n$, and write $M_{\R} = M \otimes_{\Z} \R$. Fix a full-dimensional lattice polytope $P \subset M_{\R}$, and let $A = P \cap M$. The polytope $P$ is \emph{smooth} if the primitive edge directions at each vertex form a basis of $M$. It is \emph{reflexive} if some lattice translate contains the origin in its interior and has a lattice polytope as its polar. It has the \emph{integer decomposition property} if every lattice point in $dP$ is a sum of $d$ lattice points in $P$, for every integer $d\geq1$. 

A \emph{triangulation} of $P$ is a simplicial complex with vertices in $A$ whose simplices cover $P$. We normalize volume so that $\conv\{0,u_1,\ldots,u_n\}$ has volume one for every basis $u_1,\ldots,u_n$ of $M$. A lattice $n$-simplex is \emph{unimodular} if its normalized volume is one,
and a triangulation is unimodular if all its maximal simplices are unimodular. Every point of $A$ is then a vertex.

For a function $h\colon A\to\R$, projecting the lower faces of
\[
 \conv\{(a,h(a)):a\in A\}\subset M_{\R}\times\R
\]
to $M_{\R}$ gives the \emph{regular subdivision} induced by $h$. A triangulation is \emph{regular} if it arises in this way. A triangulation is \emph{flag} if its faces are exactly the cliques of its edge graph, or equivalently if every minimal nonface has two vertices. A \emph{quadratic triangulation} is a regular, unimodular, flag triangulation. In this section, we recall several geometric constructions of quadratic triangulations from \cite{HPPS}.

\subsection{Products, triangulations of type \texorpdfstring{$A$}{A}, and chimneys}\label{sec:structural}

If a smooth reflexive polytope $P$ is a nontrivial product of lattice polytopes, then its factors are again smooth and reflexive. Quadratic triangulations of the factors give one of $P$ by the staircase triangulation of each product of simplices \cite[Proposition~2.11]{HPPS}.

If $P$ is cut out by roots of type $A$, meaning that in suitable lattice coordinates each facet lies in a hyperplane $x_i = k$ or $x_i - x_j = k$ for some integer $k$, then the arrangement of all such hyperplanes cuts $P$ into a quadratic triangulation \cite[Theorem~3.3]{HPPS}.

Certain projections allow us to use quadratic triangulations already found in lower dimension. Suppose a coordinate $t$ occurs in just two primitive facet inequalities of $P$, with coefficients $1$ and $-1$. Writing $x$ for the remaining coordinates and $Q$ for the projection of $P$, we have
\[
P = \{(x,t) : x \in Q,\ \ell(x) \leq t \leq \ell'(x)\}
\]
for integral affine functions $\ell$ and $\ell'$. Then $P$ is called a \emph{chimney} over $Q$, and $Q$ is called its \emph{base}. The pullback of any quadratic triangulation of $Q$ is refined by a quadratic triangulation of $P$ \cite[Theorem~2.8]{HPPS}. Note that $Q$ is smooth, but need not be reflexive. We repeat this reduction when possible, stopping at a polytope $Q$ for which a quadratic triangulation is known, such as a smooth reflexive polytope of smaller dimension or a polygon with at least four boundary lattice points.

\subsection{Triangulations by projection}\label{sec:projection}

The chimney construction of Section~\ref{sec:structural} works for polytopes that have only one upper facet and one lower facet with respect to the height given by the coordinate $t$. It generalizes to some polytopes with multiple upper and lower facets, as follows. To apply the construction repeatedly, we start with a subdivided polytope.

Let $\Sigma$ be a regular lattice subdivision of $P$, and let $\pi$ be the projection along a primitive lattice vector. Choose lattice coordinates $(x,t)$ on $M$ in which $\pi(x,t) = x$, and write $Q = \pi(P)$. The \emph{pushforward subdivision} $\pi_*\Sigma$ is the coarsest subdivision of $Q$ in which the projection of every face of $\Sigma$ is a union of cells.

We use the following variant of \cite[Theorem~2.10]{HPPS}.

\begin{theorem}\label{thm:lifting}
Suppose that each maximal cell $\sigma$ of $\Sigma$ is of the form
\begin{equation}\label{eq:bounds}
\sigma = \{(x,t) : x \in \pi(\sigma),\ \ell_i(x) \leq t \leq \ell'_j(x) \text{ for all } i,j\},
\end{equation}
where the $\ell_i$ and $\ell'_j$ are integral affine functions. If $Q$ has a quadratic triangulation refining $\pi_*\Sigma$, then $P$ has a quadratic triangulation refining $\Sigma$.
\end{theorem}

\begin{proof}
Let $\cT$ be a quadratic triangulation of $Q$ refining $\pi_*\Sigma$. Since the projection of each face of $\Sigma$ is a union of simplices of $\cT$, the upper and lower bounds on $t$ in each maximal cell $\sigma$ are integral affine on each simplex of $\cT$ contained in $\pi(\sigma)$. Thus the pullback of $\cT$ and its common refinement with $\Sigma$ are regular lattice subdivisions of $P$. By \cite[Lemma~2.1]{HPPS}, this common refinement is refined by a regular triangulation using all the lattice points of $P$. Such a triangulation is unimodular and flag by \cite[Theorem~2.8]{HPPS}.
\end{proof}

\begin{proposition}\label{prop:directions}
Let $\pi$ be projection along a nonzero lattice vector $u$. Suppose $|\langle u, v \rangle| \leq 1$ for every primitive normal $v$ to a facet of a maximal cell of $\Sigma$. Then $u$ is primitive, and each maximal cell of $\Sigma$ is of the form \eqref{eq:bounds}.
\end{proposition}

\begin{proof}
Fix a maximal cell $\sigma$. Its primitive facet normals span the dual vector space. Since $u \ne 0$, at least one of the pairings is $1$ or $-1$, so $u$ is primitive. Choose a lattice basis with last vector $u$. In the primitive facet inequalities of $\sigma$, the coefficient of the last coordinate is $0$, $1$, or $-1$. Solving the inequalities with nonzero coefficient for the last coordinate gives integral affine bounds as in \eqref{eq:bounds}.
\end{proof}

When $P$ is a smooth reflexive polytope with the origin in its interior and $\Sigma$ is the trivial subdivision,
the lattice vectors satisfying the hypotheses of Proposition~\ref{prop:directions} are exactly the nonzero lattice points of $P \cap (-P)$. In general,
there are only finitely many directions $u$ satisfying the hypotheses of Proposition~\ref{prop:directions}, since the facet normals of cells of $\Sigma$ span the dual vector space. 

\medskip

We now replace $\pi_*\Sigma$ by a finer subdivision cut out by hyperplanes, since refinement of such a subdivision can be tested on the edges of a triangulation; see the beginning of Section~\ref{sec:terminal}. For each face $F$ of $\Sigma$ whose projection has codimension one in $Q$ and meets its interior, take the hyperplane spanned by $\pi(F)$. These hyperplanes cut out a subdivision $\Sigma'$ refining $\pi_*\Sigma$.

We discard a projection if $\Sigma'$ has a nonlattice vertex, since every triangulation refining $\Sigma'$ must contain that vertex. Otherwise, $\Sigma'$ is a regular lattice subdivision of $Q$. We can then look for a further projection or search directly on $Q$ for a minimum height graph of cubic excess zero in which every edge is contained in a face of $\Sigma'$. In Section~\ref{sec:terminal} we describe this search and how we check whether the clique complex of such a graph is a quadratic triangulation.

\section{Searching for quadratic triangulations}\label{sec:terminal}

Let $P \subset M_{\R}$ be a full-dimensional lattice polytope, possibly obtained by projection as in Section~\ref{sec:projection}, and write $A = P \cap M$. Let $\Sigma$ be a fixed lattice subdivision of $P$. For simplicity, we assume that $\Sigma$ is induced by intersecting $P$ with finitely many rational affine hyperplanes. We are searching for a quadratic triangulation of $P$ that refines $\Sigma$. Since quadratic triangulations are flag, and flag triangulations are determined by their edge graphs, we structure our search to seek candidates for the edge graph of such a triangulation. 

We say that an edge \emph{crosses} a hyperplane if its endpoints lie strictly on opposite sides of it, and that it \emph{crosses $\Sigma$} if it crosses one of the hyperplanes cutting out $\Sigma$. A triangulation refines $\Sigma$ if and only if none of its edges crosses $\Sigma$, since a simplex lies in one of the closed halfspaces bounded by a hyperplane exactly when no two of its vertices lie strictly on opposite sides of it. Accordingly, we say that a graph with vertex set $A$ is \emph{compatible with $\Sigma$} if none of its edges crosses $\Sigma$.  

\subsection{Minimum height graphs and standard monomials}
\label{sec:fibers}

Let $S_P \subset M \times \Z$ be the semigroup generated by the points $(a,1)$ with $a \in A$, and let $\kk[S_P]$ be the semigroup ring of $P$ over a field $\kk$. The toric ideal $I_P$ is the kernel of the natural map from the polynomial ring $\kk[x_a : a \in A]$ to $\kk[S_P]$. The \emph{support} of a monomial is the set of points $a \in A$ such that $x_a$ divides it.

For $b \in M$ and $d \geq 1$, the \emph{degree $d$ fiber over $b$} consists of the monomials $x_{a_1} \cdots x_{a_d}$ with $a_1, \ldots, a_d \in A$ and $a_1 + \cdots + a_d = b$, allowing repetitions. The fiber is nonempty exactly when $(b,d) \in S_P$. For $d$ equal to two and three, we call it the \emph{quadratic fiber} and \emph{cubic fiber} over $b$, respectively. We say that an edge joining $u$ and $v$ lies in the quadratic fiber over $u + v$, identifying it with the monomial $x_u x_v$. A quadratic monomial $x_u x_v$ \emph{crosses $\Sigma$} if $u$ and $v$ lie strictly on opposite sides of one of the hyperplanes cutting out $\Sigma$.

\begin{lemma}\label{lem:unique}
Let $\cT$ be a unimodular triangulation of $P$. For every integer $d \geq 1$ and every $b \in dP \cap M$, exactly one monomial in the degree $d$ fiber over $b$ has support equal to a face of $\cT$.
\end{lemma}

\begin{proof}
The support must be the vertices of the unique simplex whose relative interior contains $b/d$. Multiplying the barycentric coordinates of $b/d$ in that simplex by $d$ gives the exponents, which are integers by unimodularity \cite[p.~366]{PayneEhrhart}.
\end{proof}

We extend a height function $h \colon A \to \mathbb Q$ to all monomials by setting $$h(x_{a_1} \cdots x_{a_d}) := h(a_1) + \cdots + h(a_d).$$ If $h$ induces a regular unimodular triangulation, then for each maximal simplex the affine function agreeing with $h$ on its vertices lies strictly below $h$ at every other point of $A$. Thus the monomial of Lemma~\ref{lem:unique} uniquely minimizes height in its fiber. In degree two these monomials are the squares and the products $x_u x_v$ indexed by edges, so $G_h$ is the edge graph of the triangulation.

\begin{definition}\label{def:consistent}
Let $G$ be a graph with vertex set $A$. A monomial is \emph{standard} with respect to $G$ if its support is a clique. For an integer $D \geq 1$, the graph $G$ is \emph{$D$-consistent} if every nonempty degree $d$ fiber with $1 \leq d \leq D$ contains exactly one standard monomial.
\end{definition}

This terminology follows \cite[Definition~4.3]{DLFMR}. For the edge graph of a unimodular flag triangulation, every clique is a face, so Lemma~\ref{lem:unique} shows that it is $D$-consistent for every $D$. A graph $G$ is $2$-consistent exactly when no edge lies in the quadratic fiber over $2a$ for $a \in A$ and exactly one edge lies in each of the other nonempty quadratic fibers. For a $2$-consistent graph $G$ and $b \in A + A$, we write $q_G(b)$ for the unique standard monomial in the quadratic fiber over $b$, so that
\begin{equation}\label{eq:square-condition}
q_G(2a) = x_a^2 \qquad (a \in A).
\end{equation}

The minimum height graph $G_h$ is $2$-consistent if and only if each nonempty quadratic fiber contains a unique monomial of minimum height and each square $x_a^2$ minimizes height in its fiber. Indeed, every square is standard, and a monomial $x_u x_v$ with $u \ne v$ is standard for $G_h$ exactly when it has minimum height in its fiber. In this case, we write $q_b = q_{G_h}(b)$ for the monomial of minimum height in the quadratic fiber over $b$. In our search, we require $G_h$ to be $2$-consistent.
We say that a height function $h$ \emph{realizes} a $2$-consistent graph $G$ if $G_h = G$. The height functions that realize $G$ form an open cone, possibly empty, whose closure is a union of cones in the Gröbner fan. After a positive rescaling of $h$, we may ensure
\begin{equation}\label{eq:pair-inequalities}
h(m) - h(q_b) \geq 1 \qquad \text{for every } m \ne q_b \text{ in the quadratic fiber over } b.
\end{equation}
Thus $G$ can be realized if and only if the system \eqref{eq:pair-inequalities}, with $q_b = q_G(b)$, has a solution, and we test this by linear programming.

\begin{lemma}\label{lem:reduction}
Let $h$ be a height function. Every monomial of minimum height in its fiber is standard for $G_h$. In particular, for every $(b,d) \in S_P$ with $d \geq 1$, the degree $d$ fiber over $b$ contains a standard monomial for $G_h$.
\end{lemma}

\begin{proof}
Every quadratic divisor of a monomial of minimum height in its fiber has minimum height in its own fiber, since otherwise replacing it by a monomial of minimum height there would lower the height. Hence such a monomial is standard for $G_h$. The second statement follows, since each nonempty fiber is finite and hence contains a monomial of minimum height.
\end{proof}

The count $n_b(G)$ of Definition~\ref{def:cubic-excess} is the number of standard monomials for $G$ in the cubic fiber over $b$. Thus $e(G)$ counts the standard monomials of degree three in excess of one per cubic fiber, and $G$ is $3$-consistent if and only if it is $2$-consistent and $n_b(G) = 1$ for every $b \in A + A + A$. By Lemma~\ref{lem:reduction}, $n_b(G_h) \geq 1$ for all such $b$, so $e(G_h) = 0$ exactly when every nonempty cubic fiber contains a unique standard monomial for $G_h$.

\begin{lemma}\label{lem:zero-excess-consistent}
Let $h$ be a height function. Then $e(G_h) = 0$ if and only if $G_h$ is $3$-consistent.
\end{lemma}

\begin{proof}
If $G_h$ is $3$-consistent, then $e(G_h) = 0$ by definition. Conversely, suppose $e(G_h) = 0$, so that every nonempty cubic fiber contains exactly one standard monomial for $G_h$. It remains to show that $G_h$ is $2$-consistent. By Lemma~\ref{lem:reduction}, in each nonempty cubic fiber, the unique standard monomial is the unique monomial of minimum height. If $x_u x_v$ is standard, then so is $x_u^2 x_v$, and comparing it with $x_u f$ for each monomial $f \neq x_u x_v$ in the quadratic fiber over $u + v$ shows that $x_u x_v$ uniquely minimizes height there. Hence each nonempty quadratic fiber contains at most one standard monomial, and it contains at least one by the same lemma, so $G_h$ is $2$-consistent.
\end{proof}

\subsection{Zero cubic excess and quadratic triangulations}\label{sec:cubic-criterion}

Suppose that $G_h$ is $2$-consistent. Fix a term order $\prec$ refining height in each degree. In each nonempty fiber, the smallest monomial with respect to $\prec$ is the unique one outside $\operatorname{in}_{\prec}(I_P)$. A cubic monomial has no quadratic divisor in this ideal precisely when its support is a clique of $G_h$. Of the $n_b(G_h)$ such monomials in a nonempty cubic fiber over $b$, one lies outside the ideal and the others are minimal cubic generators. Thus $e(G_h)$ counts the minimal cubic generators of $\operatorname{in}_{\prec}(I_P)$. When $h$ induces a regular unimodular triangulation, these generators correspond to triples of pairwise adjacent vertices that do not span a triangle.

\begin{proposition}\label{prop:cubic-criterion}
Let $h \colon A \to \mathbb Q$ be a height function. If the clique complex of $G_h$ is a unimodular triangulation of $P$, then $e(G_h) = 0$. Conversely, suppose that $P$ is smooth and that $I_P$ is generated by quadrics. If $e(G_h) = 0$, then $h$ induces a quadratic triangulation of $P$, namely the clique complex of $G_h$.
\end{proposition}

\begin{proof}
If the clique complex of $G_h$ is a unimodular triangulation, then $G_h$ is $3$-consistent, so $e(G_h) = 0$.

Conversely, suppose that $P$ is smooth, that $I_P$ is generated by quadrics, and that $e(G_h) = 0$. Then $G_h$ is $2$-consistent by Lemma~\ref{lem:zero-excess-consistent}, and by the discussion above $\operatorname{in}_{\prec}(I_P)$ has no minimal generators of degree three. Since $I_P$ is generated by quadrics, it is generated by the binomials $f - q_b$, where $f \ne q_b$ is a monomial in the quadratic fiber over $b$. The $S$-polynomial of two of these whose leading monomials share a variable has degree three, so it reduces to zero modulo these binomials, and they form a Gr\"obner basis by Buchberger's criterion. Hence $\operatorname{in}_{\prec}(I_P)$ is generated by the monomials $x_u x_v$ with $u \ne v$ not adjacent in $G_h$, so it is the Stanley--Reisner ideal of the clique complex of $G_h$. Each such $x_u x_v$ is the unique term of greatest height in its binomial, so $\operatorname{in}_h(I_P)$ contains this ideal, and the two are equal because they have the same Hilbert function. At a vertex $v$ of the smooth polytope $P$, the first lattice points along the incident edges have the form $v + u_i$, where the $u_i$ form a basis of $M$, so the differences $A - A$ generate $M$. Since $\operatorname{in}_h(I_P)$ is a squarefree monomial ideal, the subdivision induced by $h$ is therefore a unimodular triangulation with this Stanley--Reisner ideal \cite[Theorem~8.3 and Corollary~8.9]{SturmfelsGB}. It is flag because it is a clique complex.
\end{proof}

Proposition~\ref{prop:smooth-zero-excess} follows immediately, since Proposition~\ref{prop:cubic-criterion} applies whenever $P$ is smooth and $I_P$ is generated by quadrics. Thus, for smooth $P$, a height function $h$ with $e(G_h) = 0$ either induces a quadratic triangulation or shows that $I_P$ is not generated by quadrics. The following proposition gives a direct test for a quadratic triangulation. It applies to any full-dimensional lattice polytope and does not require $I_P$ to be generated by quadrics. For an $n$-simplex $\sigma$ with vertices in $A$, we write $\ell_{\sigma,h}$ for the affine function agreeing with $h$ on the vertices of $\sigma$.

\begin{proposition}\label{prop:certificate}
Let $G$ be a graph on $A$, and let $h\colon A\to\Z$.
Suppose that every maximal clique of $G$ spans a unimodular $n$-simplex, that there are $\Vol(P)$ maximal cliques, and that
\begin{equation}\label{eq:lower-facet}
 h(a)-\ell_{\sigma,h}(a)\geq1\qquad\text{for every maximal clique }\sigma\text{ and every }a\in A\setminus\sigma.
\end{equation}
Then the clique complex of $G$ is a quadratic triangulation of $P$.
If $G$ is compatible with $\Sigma$, then this triangulation refines $\Sigma$.
\end{proposition}

\begin{proof}
The inequalities make the maximal cliques lower cells of the subdivision induced by $h$, so they meet along common faces.
Their volumes sum to $\Vol(P)$, hence they cover $P$ and form a regular unimodular triangulation.
Its faces are precisely the cliques of $G$, so it is flag and its edges are the edges of $G$.
Hence it refines $\Sigma$ if $G$ is compatible with $\Sigma$.
\end{proof}

The searches in the following subsections aim to reduce the cubic excess of $G_h$ to zero. When one succeeds, we usually verify the proposed triangulation by applying Proposition~\ref{prop:certificate} to $G_h$. For the exceptions, see Sections~\ref{sec:quadratic-generation} and~\ref{sec:flow-polytopes}.

\subsection{Starting heights}\label{sec:starting-heights}

The searches described below start from a height function $h$ such that $G_h$ is $2$-consistent and compatible with $\Sigma$. Here we describe the starting heights that we use. For each hyperplane cutting out $\Sigma$, choose an integral affine function whose zero locus is that hyperplane, and denote these functions by $\varphi_1, \ldots, \varphi_r$. We consider height functions of the form
\begin{equation}\label{eq:recipe-height}
h(a) = \sum_{j=1}^r c_j\,|\varphi_j(a)| + q(a) + \varepsilon(a),
\end{equation}
where the $c_j$ are nonnegative rational numbers, $q$ is a positive definite integral quadratic form in fixed lattice coordinates, and $|\varepsilon(a)| < 1/2$ for all $a \in A$. Since $q(a - a') \geq 1$ for distinct $a, a' \in A$, every point of $A$ is a vertex of the subdivision induced by such a height function, and this subdivision refines $\Sigma$ when the $c_j$ are sufficiently large. We first test whether a height function of this form already induces a quadratic triangulation refining $\Sigma$.

The \emph{default starting height} is the height function \eqref{eq:recipe-height} with $q(a) = \|a\|^2$, the square of the Euclidean norm, with every $c_j$ equal to $c = 1 + 2\bigl(\max_A \|a\|^2 - \min_A \|a\|^2\bigr)$, and with $\varepsilon(a_i) = -\delta\, 2^i$, for a fixed ordering $a_1, a_2, \ldots$ of $A$ and a sufficiently small rational number $\delta > 0$.

\begin{lemma}\label{lem:initial-selection}
Let $h$ be the default starting height. Suppose every nonempty quadratic fiber contains a monomial that does not cross $\Sigma$. Then the monomial of minimum height in each nonempty quadratic fiber is unique, does not cross $\Sigma$, and minimizes $\|u - v\|$ among the monomials $x_u x_v$ in the fiber that do not cross $\Sigma$. In particular, $G_h$ is $2$-consistent and compatible with $\Sigma$.
\end{lemma}

\begin{proof}
Fix a nonempty quadratic fiber. For $x_u x_v$ in this fiber, each sum $\varphi_j(u)+\varphi_j(v)$ depends only on $u + v$. The triangle inequality $|\varphi_j(u)|+|\varphi_j(v)|\geq|\varphi_j(u)+\varphi_j(v)|$ is an equality when $u$ and $v$ are not strictly on opposite sides of the hyperplane $\varphi_j=0$, and otherwise the two sides differ by at least $2$, since $\varphi_j$ takes integer values on $A$. Thus $\sum_j \bigl(|\varphi_j(u)|+|\varphi_j(v)|\bigr)$ is least on the monomials that do not cross $\Sigma$, and is larger by at least $2$ on the others. Since $\|u\|^2 + \|v\|^2$ varies by less than $2c$ on the fiber, every monomial of minimum height for $\varepsilon = 0$ does not cross $\Sigma$. Among the monomials that do not cross $\Sigma$, the identity
\[
\|u\|^2 + \|v\|^2 = \tfrac12\bigl(\|u+v\|^2 + \|u-v\|^2\bigr)
\]
shows that those of minimum height for $\varepsilon = 0$ are exactly those with $\|u - v\|$ least. A square is the only such monomial in its fiber. For $\delta$ sufficiently small, $\varepsilon$ does not reverse any strict comparison, and it breaks the remaining ties, since $2^i + 2^j$ determines $\{i,j\}$.
\end{proof}

If every monomial in some nonempty quadratic fiber crosses $\Sigma$, then no unimodular triangulation refines $\Sigma$, by Lemma~\ref{lem:unique}, and we try another projection. We also start from height functions chosen to induce known regular unimodular triangulations of $P$, and from \emph{random quadratic heights}, which are of the form \eqref{eq:recipe-height} with $q$ and the $c_j$ chosen at random.

\subsection{Searching by height}\label{sec:height-search}

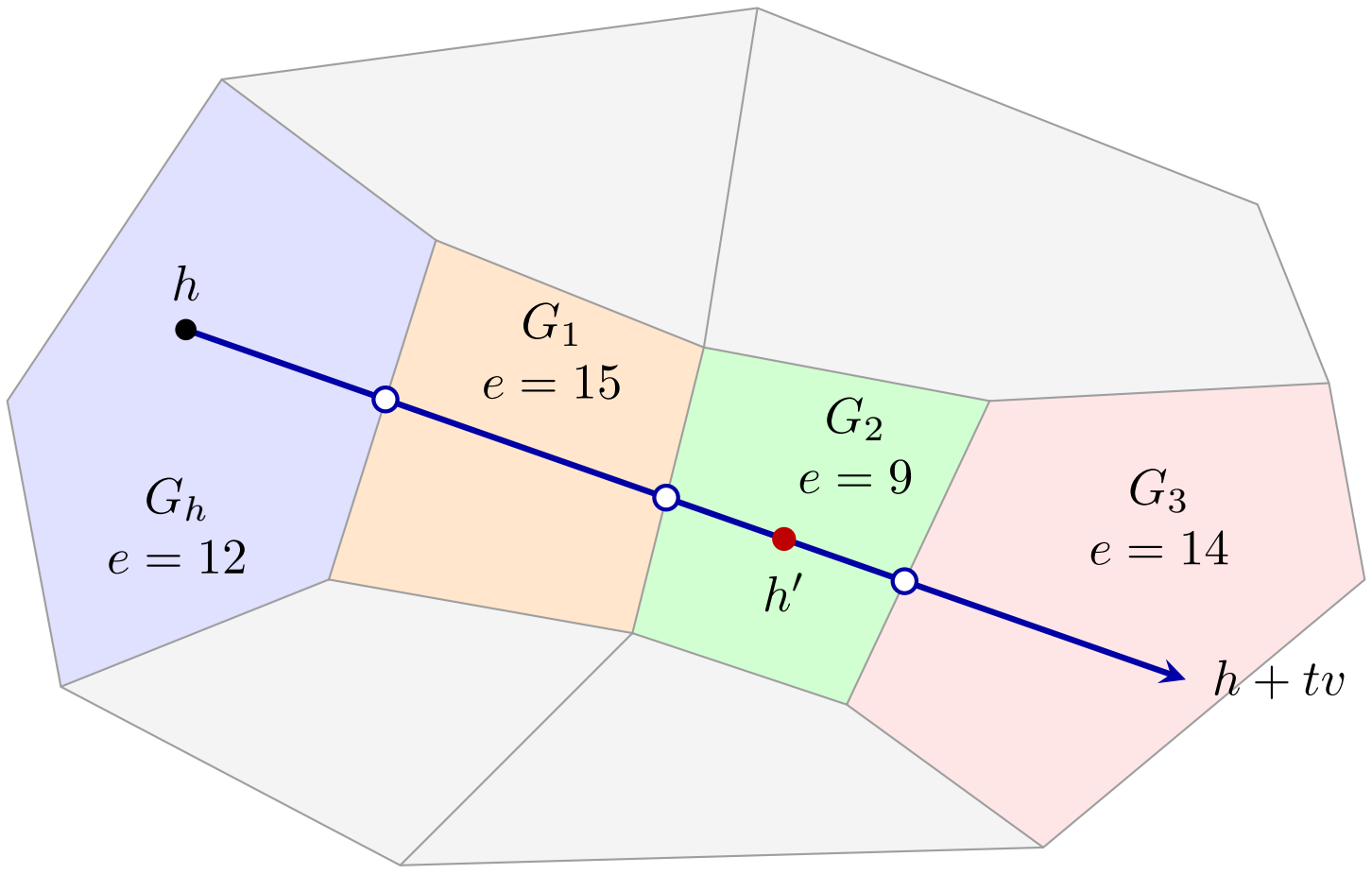
\begin{figure}[ht]
\centering
\begin{tikzpicture}[scale=1.25,>=stealth,every node/.style={font=\small}]
\coordinate (O1) at (0,2.2); \coordinate (O2) at (1.2,4.0); \coordinate (O3) at (4.2,4.4);
\coordinate (O4) at (7.0,3.3); \coordinate (P4) at (7.4,2.3); \coordinate (O5) at (7.6,1.2);
\coordinate (O6) at (5.8,-0.3); \coordinate (O7) at (2.2,-0.4); \coordinate (O8) at (0.3,0.6);
\coordinate (a) at (2.4,3.1); \coordinate (b) at (1.8,1.2); \coordinate (c) at (3.9,2.5);
\coordinate (d) at (3.5,0.9); \coordinate (e) at (5.5,2.2); \coordinate (f) at (4.7,0.5);
\fill[gray!9] (O2)--(O3)--(c)--(a)--cycle (O3)--(O4)--(P4)--(e)--(c)--cycle (O8)--(b)--(d)--(O7)--cycle (O7)--(d)--(f)--(O6)--cycle;
\fill[blue!12] (O1)--(O2)--(a)--(b)--(O8)--cycle;
\fill[orange!20] (a)--(c)--(d)--(b)--cycle;
\fill[green!18] (c)--(e)--(f)--(d)--cycle;
\fill[red!10] (e)--(P4)--(O5)--(O6)--(f)--cycle;
\draw[gray!75] (O1)--(O2)--(O3)--(O4)--(P4)--(O5)--(O6)--(O7)--(O8)--cycle;
\draw[gray!75] (O2)--(a)--(b)--(O8) (a)--(c)--(d)--(b) (c)--(e)--(f)--(d) (O3)--(c) (e)--(P4) (d)--(O7) (f)--(O6);
\draw[very thick,blue!65!black,->] (1.0,2.6)--(6.6,0.64) node[right=1pt,black] {$h + tv$};
\fill (1.0,2.6) circle (1.7pt) node[above=2pt] {$h$};
\foreach \p in {(2.118,2.209),(3.690,1.659),(5.025,1.191)} \filldraw[draw=blue!65!black,fill=white,thick] \p circle (1.9pt);
\fill[red!75!black] (4.35,1.4275) circle (1.9pt) node[below=3pt,black] {$h'$};
\node[align=center] at (0.95,1.5) {$G_h$\\$e = 12$};
\node[align=center] at (3.05,2.48) {$G_1$\\$e = 15$};
\node[align=center] at (4.75,1.95) {$G_2$\\$e = 9$};
\node[align=center] at (6.45,1.55) {$G_3$\\$e = 14$};
\end{tikzpicture}
\caption{A ray from $h$ crossing the cones of four minimum height graphs, labeled with their cubic excess $e$. The search moves to $h'$ in the first interval where the cubic excess is less than $e(G_h)$.}
\label{fig:height-search}
\end{figure}

We now describe our basic search, which moves the height function along rays and records how the minimum height graph and its cubic excess change. Along a ray $h + tv$ with $v \in \Z^A$, the height of each quadratic monomial is affine in $t$. In each quadratic fiber, the set of monomials of minimum height changes at only finitely many values of $t$. These values divide the ray into finitely many open intervals, on each of which the minimum height graph and its cubic excess are constant (Figure~\ref{fig:height-search}). In practice, we use rays that change the heights of one to four lattice points. 

\begin{algorithm}[Height search]\label{alg:height-search}
Start with a rational height function $h$ such that $G_h$ is $2$-consistent and compatible with $\Sigma$, for instance the default starting height of Section~\ref{sec:starting-heights}. Fix an integer $k \geq 0$ and limits on the number of moves and the number of rounds.
\begin{enumerate}
\item[\textbf{H1.}] \textbf{Test for a quadratic triangulation.} Compute $e(G_h)$. If it is zero, clear denominators in $h$ and apply the checks of Proposition~\ref{prop:certificate}. Return the certificate if they succeed and $h$ otherwise.
\item[\textbf{H2.}] \textbf{Follow rays.} Choose finitely many directions $v$ at random, each changing the heights of at most four points of $A$. Examine successive open intervals along each ray $h + tv$. On each interval where the minimum height graph is $2$-consistent and compatible with $\Sigma$, compute its cubic excess. It suffices to recount triples containing an edge that was added or removed.
\item[\textbf{H3.}] \textbf{Move.} If some tested interval has cubic excess less than $e(G_h)$, replace $h$ by $h + tv$ for a rational $t$ in the first such interval found. The ray may pass through intervals of higher excess on the way. Otherwise, consider the tested intervals whose minimum height graphs have not been visited recently and whose cubic excess is at most $k$ more than the least cubic excess found so far (if there are none, go to H4). Choose one of these, and replace $h$ by $h + tv$ for a rational $t$ in that interval. Return to H1, unless the limit on the number of moves has been reached.
\item[\textbf{H4.}] \textbf{Start a new round.} Among the height functions found so far, choose one of least cubic excess. Optionally recenter it, as described below. Return to H1 with this height function, unless the limit on the number of rounds has been reached, in which case return the chosen height function of least cubic excess.
\end{enumerate}
\end{algorithm}

\noindent Each replacement of $h$ in H3 is a \emph{move}, and the moves between two visits to H4 form a \emph{round}. A move may raise the cubic excess, but never to more than $k$ above the least value found so far.

To \emph{recenter} a height function $h$, we replace it by a height function with values in $[-1,1]$ that realizes $G_h$ and maximizes the least of the differences on the left side of \eqref{eq:pair-inequalities}, which we find by linear programming. The minimum height graph is unchanged, but rays from the new height function pass through different cones and, in practice, often reach lower cubic excess.

\subsection{Finding nearby auxiliary graphs}\label{sec:nearby-flag}

An \emph{auxiliary graph} is a $3$-consistent graph compatible with $\Sigma$. It need not be a minimum height graph; for example, the edge graph of a unimodular flag triangulation refining $\Sigma$ is an auxiliary graph, by Lemma~\ref{lem:unique}, whether or not the triangulation is regular. By Lemma~\ref{lem:zero-excess-consistent}, a minimum height graph compatible with $\Sigma$ has cubic excess zero if and only if it is itself an auxiliary graph.

The \emph{disagreement fibers} of two $2$-consistent graphs $G_1$ and $G_2$ are the quadratic fibers over the sums in
\[
\operatorname{Dis}(G_1,G_2) = \{b \in A + A : q_{G_1}(b) \ne q_{G_2}(b)\},
\]
and the \emph{distance} between the two graphs is $\delta(G_1,G_2) = \#\operatorname{Dis}(G_1,G_2)$.

Let $h$ be a height function such that $G_h$ is $2$-consistent and compatible with $\Sigma$, and let $G'$ be an auxiliary graph. If $\delta(G',G_h) = 0$, then $G_h = G'$, and hence $e(G_h) = 0$. When Algorithm~\ref{alg:height-search} ends at positive cubic excess, we search instead on pairs $(G_h,G')$, seeking to decrease $\bigl(e(G_h), \delta(G',G_h)\bigr)$ in the lexicographic order. Keeping $h$ fixed, we look for an auxiliary graph closer to $G_h$ (Algorithm~\ref{alg:nearby-flag}). Keeping $G'$ fixed, we use the disagreement fibers to choose several quadratic fibers in which to replace the standard monomial for $G_h$ by that for $G'$, and then test whether the resulting graph can be realized (Section~\ref{sec:pair-search}). Such a step may change the heights of many lattice points, whereas each move of Algorithm~\ref{alg:height-search} changes at most four.

We find a first auxiliary graph with a Boolean satisfiability (SAT) solver, building on the method of \cite{DLFMR}, starting from $G_h$ itself. For each quadratic fiber, we specify the monomials among which the solver may choose the standard monomial of the new graph; these form the \emph{domain} of the fiber. In the quadratic fiber over each lattice point of the form $2a$, the domain is $\{x_a^2\}$. 
Consider the cubic fibers in which $G_h$ has more than one standard monomial.
In every other quadratic fiber, if the standard monomial of $G_h$ shares at least one variable with one of the standard monomials of $G_h$ in these cubic fibers, the domain consists of this monomial together with a few monomials of least height whose edges do not cross $\Sigma$; otherwise, the domain consists of the standard monomial of $G_h$ alone. We ask the solver for a choice of one monomial from each domain such that every cubic fiber has exactly one standard monomial. If there is none, we enlarge more domains and repeat, and if there is one, we return as many fibers as possible to the standard monomial of $G_h$. The graph found is $3$-consistent and compatible with $\Sigma$, but it need not be the edge graph of a triangulation.

\begin{figure}[ht]
\centering
\begin{tikzpicture}[scale=1.0,>=stealth,every node/.style={font=\small},pt/.style={circle,fill,inner sep=1.3pt},gp/.style={circle,fill=gray!70,inner sep=0.9pt}]
\begin{scope}
\coordinate (a) at (0,0); \coordinate (u) at (2.4,0); \coordinate (v) at (0,2.2); \coordinate (r) at (2.4,2.2); \coordinate (w) at (4.2,1.1);
\coordinate (s1) at (2.55,0.43); \coordinate (s2) at (4.05,0.67); \coordinate (s3) at (1.1,1.35); \coordinate (s4) at (3.1,1.95);
\fill[blue!10] (a)--(r)--(w)--cycle;
\draw[gray!70,thick] (s1)--(s2) (s3)--(s4);
\foreach \p in {s1,s2,s3,s4} \node[gp] at (\p) {};
\draw[thick] (a)--(r)--(w)--cycle;
\node[pt,label=below left:$a$] at (a) {}; \node[pt,label=below:$u$] at (u) {}; \node[pt,label=above left:$v$] at (v) {};
\node[pt,label=above:$r$] at (r) {}; \node[pt,label=right:$w$] at (w) {};
\node at (2.1,-0.85) {$x_a x_r x_w$ standard};
\end{scope}
\draw[->,gray,thick] (4.95,1.1)--(5.75,1.1);
\begin{scope}[xshift=6.5cm]
\coordinate (a) at (0,0); \coordinate (u) at (2.4,0); \coordinate (v) at (0,2.2); \coordinate (r) at (2.4,2.2); \coordinate (w) at (4.2,1.1);
\coordinate (s1) at (2.55,0.43); \coordinate (s2) at (4.05,0.67); \coordinate (s3) at (1.1,1.35); \coordinate (s4) at (3.1,1.95);
\fill[green!14] (u)--(v)--(w)--cycle;
\draw[gray!80,dashed] (s1)--(s2) (s3)--(s4) (a)--(r);
\foreach \p in {s1,s2,s3,s4} \node[gp] at (\p) {};
\draw (a)--(w) (r)--(w);
\draw[very thick,green!45!black] (u)--(v)--(w)--cycle;
\node[pt,label=below left:$a$] at (a) {}; \node[pt,label=below:$u$] at (u) {}; \node[pt,label=above left:$v$] at (v) {};
\node[pt,label=above:$r$] at (r) {}; \node[pt,label=right:$w$] at (w) {};
\node at (2.1,-0.85) {$x_u x_v x_w$ standard};
\end{scope}
\end{tikzpicture}
\caption{Replacing $x_a x_r x_w$ by $x_u x_v x_w$ changes the edges in three quadratic fibers. The edge $uv$ replaces $ar$, and $uw$ and $vw$, if they are not already edges, replace the edges shown in gray, which have the same midpoints.}
\label{fig:domains}
\end{figure}
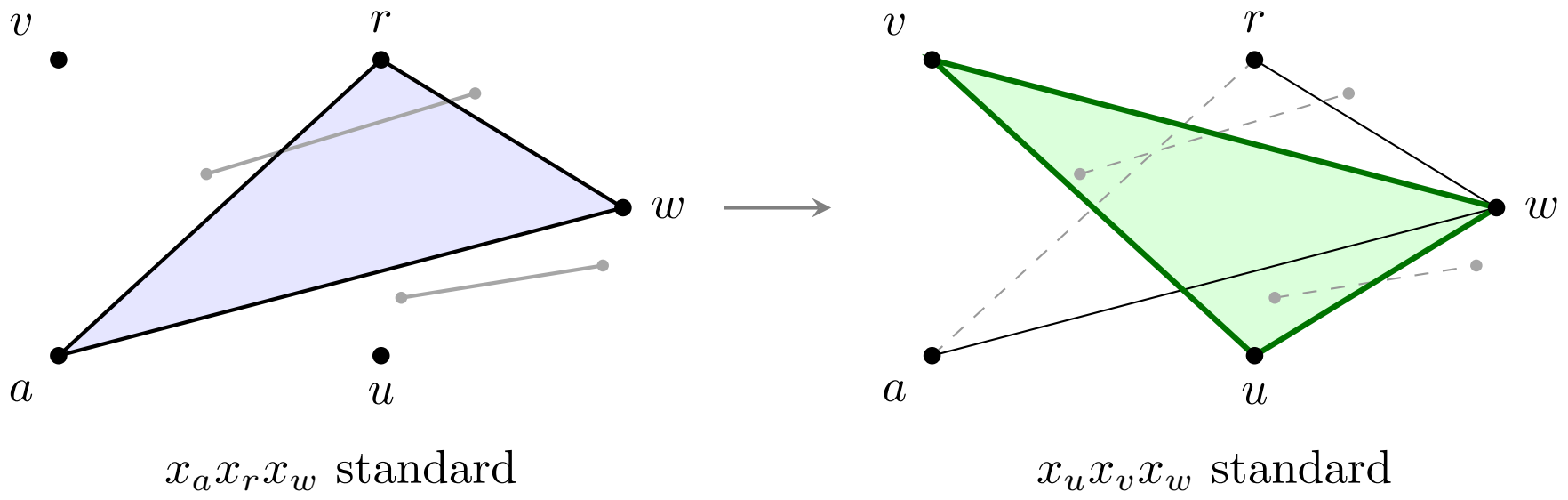

To find an auxiliary graph closer to $G_h$, we again use a SAT solver, now with domains built around the disagreement fibers. The smallest useful domains consist of $q_{G'}(b)$ and $q_b$ in each disagreement fiber, and the common standard monomial of $G'$ and $G_h$ in every other fiber. These are usually too restrictive, because a cubic monomial is standard only if each of its quadratic divisors is, so a change in one quadratic fiber may require changes in others. For example, suppose that $q_{G'}(b) = x_a x_r$ and $q_b = x_u x_v$ in a disagreement fiber, and that $x_a x_r x_w$ is standard for $G'$, with $a,r,u,v,w$ distinct, as in Figure~\ref{fig:domains}. Replacing $x_a x_r$ by $x_u x_v$ leaves the cubic fiber of $x_a x_r x_w$ without a standard monomial, unless another takes its place. For $x_u x_v x_w$ to do so, $x_u x_w$ and $x_v x_w$ must also be standard, so we add them to the domains of their quadratic fibers. We do this for every disagreement fiber and every such $w$. Similarly, when a new monomial becomes standard in a cubic fiber, the monomial that was standard for $G'$ must cease to be standard. We therefore also enlarge the domains of the fibers containing its nonsquare quadratic divisors, adding the three monomials of least height and the standard monomials for auxiliary graphs found earlier.

\Needspace{8\baselineskip}
\begin{algorithm}[Searching for a nearby auxiliary graph]\label{alg:nearby-flag}
Start with a height function $h$ such that $G_h$ is $2$-consistent and compatible with $\Sigma$, and an auxiliary graph $G'$.
\begin{enumerate}
\item[\textbf{N1.}] \textbf{Choose the domains.} Begin with $q_{G'}(b)$ and $q_b$ for $b \in \operatorname{Dis}(G',G_h)$, and with the common standard monomial in every other quadratic fiber. Enlarge the domains as described above, excluding monomials that cross $\Sigma$.
\item[\textbf{N2.}] \textbf{Search.} Use a SAT solver to seek a $3$-consistent graph $G$ whose standard monomial in each quadratic fiber lies in the domain of that fiber, with $\delta(G,G_h) < \delta(G',G_h)$.
\item[\textbf{N3.}] \textbf{Repeat.} If such a graph $G$ is found, replace $G'$ by $G$ and return to N1. Otherwise, return $G'$.
\end{enumerate}
\end{algorithm}

Only the cubic fibers containing a monomial divisible by an element of a domain with more than one element need to be examined in N2, since $G$ has the same standard monomial as $G'$ in every other cubic fiber. We stop when the solver finds no closer graph or reaches a time limit.

\subsection{Searching on pairs}\label{sec:pair-search}

We now describe how we use $G'$ to change $G_h$ in several quadratic fibers at once. Replacing $q_b$ by $q_{G'}(b)$ in every disagreement fiber gives $G'$, which has cubic excess zero but need not be a minimum height graph. We therefore make this replacement in only some of the disagreement fibers. If we do so in an arbitrary set of disagreement fibers, then a cubic monomial may have some quadratic divisors that are standard for $G'$ and others that are standard only for $G_h$, and its fiber may be left with no standard monomial, or with several. Accordingly, we group the disagreement fibers as follows.

\begin{figure}[ht]
\centering
\begin{tikzpicture}[x=1.05cm,y=1cm,every node/.style={font=\small},
  q/.style={draw,rectangle,minimum width=0.95cm,minimum height=0.62cm,inner sep=1pt,fill=white},
  c/.style={draw,ellipse,minimum width=1.15cm,minimum height=0.62cm,inner sep=1pt,fill=white}]
\fill[gray!18,rounded corners=6pt] (-0.25,-1.05) rectangle (5.25,2.45);
\draw[thick,rounded corners=6pt] (-0.25,-1.05) rectangle (5.25,2.45);
\draw[dashed,rounded corners=6pt] (5.75,-1.05) rectangle (7.65,2.45);
\draw[dashed,rounded corners=6pt] (8.15,-1.05) rectangle (11.25,2.45);
\node[q,fill=gray!35] (b1) at (1.55,1.8) {$b_1$};
\node[q,fill=gray!35] (b2) at (3.45,1.8) {$b_2$};
\node[q] (b3) at (6.7,1.8) {$b_3$};
\node[q] (b4) at (8.9,1.8) {$b_4$};
\node[q] (b5) at (10.5,1.8) {$b_5$};
\node[c] (c1) at (0.6,0) {$b'_1$};
\node[c] (c2) at (2.5,0) {$b'_2$};
\node[c] (c3) at (4.4,0) {$b'_3$};
\node[c] (c4) at (6.7,0) {$b'_4$};
\node[c] (c5) at (9.7,0) {$b'_5$};
\draw (b1)--(c1) (b1)--(c2) (b2)--(c2) (b2)--(c3) (b3)--(c4) (b4)--(c5) (b5)--(c5);
\node at (0.6,-0.68) {$2 \to 1$};
\node at (2.5,-0.68) {$1 \to 1$};
\node at (4.4,-0.68) {$2 \to 1$};
\node at (6.7,-0.68) {$2$};
\node at (9.7,-0.68) {$1$};
\end{tikzpicture}
\caption{A schematic picture of $B(G',G_h)$, showing five disagreement fibers (boxes) and some of the cubic fibers that they meet (ovals), with the number of standard monomials for $G_h$ in each cubic fiber. Replacing $q_{b_1}$ and $q_{b_2}$ by the standard monomials for $G'$ changes these numbers in the shaded component as shown, lowering the contribution of these three fibers to the cubic excess by $2$.}
\label{fig:components}
\end{figure}
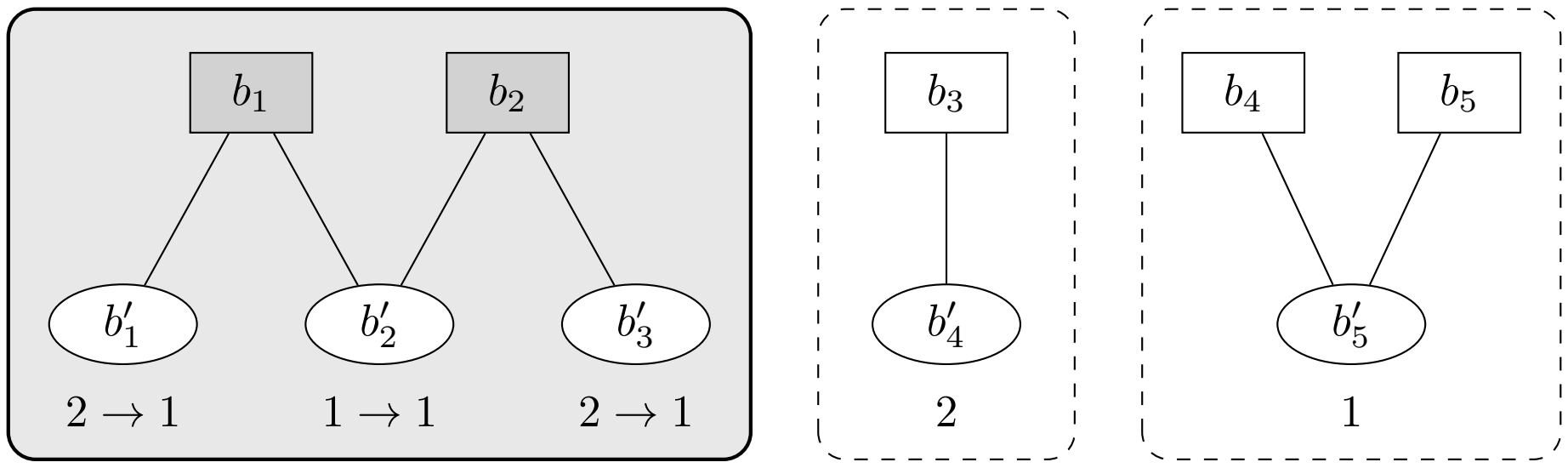

We say that the disagreement fiber over $b$ \emph{meets} the cubic fiber over $b'$ if the latter contains a monomial that is standard for $G' \cup G_h$ and divisible by $q_{G'}(b)$ or $q_b$. We use $G' \cup G_h$ here because a graph that agrees with $G'$ in some disagreement fibers and with $G_h$ in the others may have standard monomials that are standard for neither. Let $B(G',G_h)$ be the bipartite graph whose vertices are the disagreement fibers and the cubic fibers that they meet, with an edge for each such pair. See Figure~\ref{fig:components}. For example, if $u$, $v$, and $w$ form a clique of $G_h$ in Figure~\ref{fig:domains}, then the disagreement fibers among the three quadratic fibers shown there all meet the cubic fiber over $u + v + w$, and hence lie in one component.

\begin{lemma}\label{lem:component-transfer}
Let $C$ be a union of connected components of $B(G',G_h)$, and let $G$ be the graph that agrees with $G'$ in the disagreement fibers in $C$ and with $G_h$ in every other quadratic fiber. Then $G$ is $2$-consistent and compatible with $\Sigma$. Moreover, $n_{b'}(G) = 1$ for each cubic fiber over $b'$ in $C$, and $n_{b'}(G) = n_{b'}(G_h)$ for every other $b'$. In particular, $e(G) \leq e(G_h)$, with strict inequality if and only if $n_{b'}(G_h) > 1$ for some cubic fiber over $b'$ in $C$.
\end{lemma}

\begin{proof}
In each quadratic fiber, the standard monomial for $G$ is that of $G'$ or that of $G_h$. Hence $G$ is $2$-consistent, compatible with $\Sigma$, and contained in $G' \cup G_h$. Let $m$ be a monomial in the cubic fiber over $b'$ that is standard for $G$, for $G'$, or for $G_h$. Then $m$ is standard for $G' \cup G_h$. A quadratic divisor of $m$ in a disagreement fiber over $b$ is then $q_{G'}(b)$ or $q_b$, so this fiber meets the cubic fiber over $b'$. If the cubic fiber over $b'$ is in $C$, then all of these disagreement fibers are in $C$, so $G$ agrees with $G'$ in each of them, and $m$ is standard for $G$ if and only if it is standard for $G'$. Otherwise, none of them is in $C$, and $m$ is standard for $G$ if and only if it is standard for $G_h$. The lemma follows, since $n_{b'}(G') = 1$.
\end{proof}

The graph $G$ need not be a minimum height graph, so we test whether it can be realized. We make this test for the whole union $C$ at once, since the graphs for two components may each be realized when the graph for their union cannot.

\Needspace{8\baselineskip}
\begin{algorithm}[Search on pairs]\label{alg:pair-search}
Start with a rational height function $h$ such that $G_h$ is $2$-consistent and compatible with $\Sigma$, with $e(G_h) > 0$, and an auxiliary graph $G'$, if one has been found. Fix a limit on the number of passes.
\begin{enumerate}
\item[\textbf{P1.}] \textbf{Move the auxiliary graph.} If there is an auxiliary graph $G'$, apply Algorithm~\ref{alg:nearby-flag} and replace $G'$ by the auxiliary graph that it returns.
\item[\textbf{P2.}] \textbf{Change $G_h$ on components.} If there is an auxiliary graph $G'$, form $B(G',G_h)$. For each connected component that contains a cubic fiber with more than one standard monomial for $G_h$, test whether the graph $G$ of Lemma~\ref{lem:component-transfer} can be realized. Then make the same test for unions of the components for which it succeeds. If some of the graphs tested can be realized, choose one of least cubic excess, recenter a height function that realizes it, and replace $h$ by the result.
\item[\textbf{P3.}] \textbf{Change $G_h$ in a few fibers.} If $h$ was not replaced in P2, let $V \subset A$ be the set of lattice points that appear in a standard monomial for $G_h$ in the cubic fiber over some $b$ with $n_b(G_h) > 1$. Use a SAT solver to seek a $2$-consistent graph $G$ of lower cubic excess, compatible with $\Sigma$ and with a standard monomial in every nonempty cubic fiber, that agrees with $G_h$ except in the quadratic fibers whose edge in $G_h$ has both endpoints in $V$. In those fibers, the standard monomial for $G$ is chosen from that for $G_h$, that for $G'$ if there is an auxiliary graph, and a fixed number of the monomials next above it in height that do not cross $\Sigma$, since a height function close to $h$ can only replace $q_b$ by a monomial of nearly the same height.  If $G$ can be realized, recenter a height function that realizes it and replace $h$ by the result; if not, exclude $G$ by its dependence~\eqref{eq:dependence} below and search again.
\item[\textbf{P4.}] \textbf{Search by height.} If $h$ was not replaced in P2 or P3, apply Algorithm~\ref{alg:height-search} starting from $h$. If it returns a certificate, return this certificate. Otherwise, replace $h$ by the height function that it returns, discard $G'$, and look for a new auxiliary graph, starting from $G_h$ as in Section~\ref{sec:nearby-flag}.
\item[\textbf{P5.}] \textbf{Test for a quadratic triangulation.} If $e(G_h) = 0$, clear denominators in $h$ and apply the checks of Proposition~\ref{prop:certificate}. Return the certificate if they succeed and $h$ otherwise. If $e(G_h) > 0$, return to P1, unless the limit on the number of passes has been reached, in which case return $h$.
\end{enumerate}
\end{algorithm}

\noindent Each execution of steps P1 to P5 is a \emph{pass}. When there is an auxiliary graph, steps P1, P2, and P3 lower $\bigl(e(G_h), \delta(G', G_h)\bigr)$ in the lexicographic order whenever they change the pair. Without one, step P3 lowers the cubic excess whenever it changes $h$. Step P4 does not raise the cubic excess. We also restart from other auxiliary graphs and height functions.

If a $2$-consistent graph cannot be realized, then Farkas's lemma \cite[Section~1.4]{Ziegler} gives quadratic monomials $m_1, \ldots, m_N$, where $m_i$ lies in the same fiber as a standard monomial $q_i \ne m_i$ for the graph, and positive integers $\lambda_1, \ldots, \lambda_N$ such that
\begin{equation}\label{eq:dependence}
m_1^{\lambda_1} \cdots m_N^{\lambda_N} = q_1^{\lambda_1} \cdots q_N^{\lambda_N}.
\end{equation}
We call this a \emph{dependence}. Since the two sides have the same height for every height function, no $2$-consistent graph for which all of the $q_i$ are standard can be realized, and we exclude every such graph from later searches and tests. We check each realizing height function and each dependence in exact arithmetic.

\section{Computations in dimensions six through nine}\label{sec:computation}

We treat the smooth reflexive polytopes in order of increasing dimension, because the geometric constructions of Section~\ref{sec:structural} leverage the existence of quadratic triangulations in smaller dimension. We first construct quadratic triangulations of the two six-dimensional and sixteen seven-dimensional polytopes not covered by \cite[Table~3.1]{HPPS}, and then treat every smooth reflexive polytope in dimensions eight and nine. Where the constructions of Section~\ref{sec:structural} do not apply, we project as in Section~\ref{sec:projection} and then search on the projected polytope. This is possible in every case except the transportation polytopes $T(3,4)$ and $T(3,5)$, for which we search without projection. We begin with three polytopes that require particular attention.

\subsection{The polytopes \texorpdfstring{$R$, $T(3,4)$, and $T(3,5)$}{R, T(3,4), and T(3,5)}}\label{sec:three-polytopes}

For $r,s\geq2$, the transportation polytope $T(r,s)$ consists of the nonnegative real $r\times s$ matrices whose rows sum to $s$ and whose columns sum to $r$. It is reflexive, and it is smooth when $r$ and $s$ are coprime. See \cite{DeLoeraKim}. The two six-dimensional polytopes not covered by \cite[Table~3.1]{HPPS} are $T(3,4)$ and a flow polytope $R$, which consists of the nonnegative real $3 \times 3$ matrices whose columns sum to $3$ and whose rows sum to at least $2$. Its points are the flows on a directed graph with edges $s \to p_i$ and $p_i \to t_j$, for $1 \leq i,j \leq 3$, whose net flow, outgoing minus incoming, is $3$ at $s$, $2$ at each $p_i$, and $-3$ at each $t_j$; the matrix records the flows on the edges $p_i \to t_j$. 
See Table~\ref{tab:transport-data}.

\begin{table}[ht]
\centering
\begin{tabular}{lrrrrrr}
\toprule
Polytope & Dimension & Facets & Lattice points & $\Vol(P)$ & Directions & Passing\\
\midrule
$R$ & 6 & 12 & 424 & 25,569 & 87 & 9\\
$T(3,4)$ & 6 & 12 & 415 & 25,020 & 87 & 0\\
$T(3,5)$ & 8 & 15 & 3,391 & 5,128,095 & 495 & 0\\
\bottomrule
\end{tabular}
\par\nobreak\addvspace{\abovecaptionskip}
\caption{The polytopes $R$, $T(3,4)$, and $T(3,5)$, with database identifiers \texttt{F.6D.0803}, \texttt{F.6D.2616}, and \texttt{F.8D.196523}. The last two columns count the directions satisfying the hypotheses of Proposition~\ref{prop:directions}, up to sign, and those that pass the test of Section~\ref{sec:projection}.}
\label{tab:transport-data}
\end{table}

Let $P$ be one of these polytopes, with the trivial subdivision, translated so that its interior lattice point is the origin. The directions satisfying the hypotheses of Proposition~\ref{prop:directions} are then the nonzero lattice points of $P \cap (-P)$. For each of them, we computed the vertices of the subdivision $\Sigma'$ of Section~\ref{sec:projection}. For $T(3,4)$ and $T(3,5)$, it has a nonlattice vertex in every case, so the test of Section~\ref{sec:projection} discards all of them. For $R$, it has only lattice vertices exactly when the direction has entries $1$ and $-1$ in one column and zeros elsewhere.

The \emph{facet dicing} of a lattice polytope is the subdivision cut out by the hyperplanes that are parallel to a facet and contain a lattice point. For $T(r,s)$, these are the hyperplanes on which an entry is a fixed integer, and for $R$ also those on which a row sum is. In both cases, the cells are lattice polytopes, by total unimodularity, and the pulling refinements are regular unimodular triangulations \cite[\S3.2.1]{DLRS}, \cite[Theorem~2.4]{HPPS}.

\begin{proposition}\label{prop:dicing}
Let $P$ be the flow polytope $R$ or a transportation polytope $T(r,s)$ with $r,s \geq 3$. Then no triangulation of $P$ refining its facet dicing is flag.
\end{proposition}

\begin{proof}
The Birkhoff polytope $B_3$ of doubly stochastic $3\times3$ matrices has dimension four, and its lattice points are the six permutation matrices. Any two of them span an edge, because the union of two distinct perfect matchings in $K_{3,3}$ contains only one cycle. So the edge graph of every triangulation of $B_3$ is the complete graph on six vertices. Since $B_3$ has dimension four, no such triangulation is flag.

In the upper left $3 \times 3$ block, restrict the diagonal entries to $[0, 1]$ and the other entries to $[1, 2]$. Fix all entries outside this block at one. For $R$, fix the row sums at three as well. These conditions define a face $F$ of the facet dicing. Subtracting one from each off-diagonal entry of the block gives a doubly stochastic matrix, and thus identifies $F$ with $B_3$. A triangulation refining the facet dicing restricts to a triangulation of $F$. Since $F$ is convex, this restriction is the induced subcomplex on the six lattice points of $F$, so a flag refinement would give a flag triangulation of $B_3$.
\end{proof}

\subsection{Completing the computations in dimensions six and seven}\label{sec:six-seven}

The flow polytope $R$ is settled by projection (Theorem~\ref{thm:lifting}). Let $u$ be a matrix with entries $1$ and $-1$ in one column and zeros elsewhere. The projection of $R$ along $u$ is a five-dimensional polytope with $232$ lattice points, subdivided by two hyperplanes, and the height search of Section~\ref{sec:height-search}, beginning from the default starting height, reduces the cubic excess to zero.

Since no projection of $T(3,4)$ passes the test of Section~\ref{sec:projection}, we search on all $415$ lattice points. We start from the edge graph of a unimodular triangulation constructed from the flow structure, following Berggren \cite{BerggrenFraming}. This graph has cubic excess $88$. A linear program for \eqref{eq:pair-inequalities} gives a height function that realizes it. Starting from this height function, a typical run of Algorithm~\ref{alg:height-search} reached cubic excess zero after $106$ moves. Since the directions are chosen at random, the number of moves varies; in forty runs, it ranged from $80$ to $528$.

The sixteen seven-dimensional polytopes missing from \cite[Table~3.1]{HPPS} are handled as follows. Five are products with an interval or chimneys over $R$ or $T(3,4)$, so the constructions of Section~\ref{sec:structural} apply. The other eleven are settled by projection (Theorem~\ref{thm:lifting}). Ten project to three-dimensional polytopes with between $52$ and $184$ lattice points, subdivided by at most seven hyperplanes, and on each the default starting height of Section~\ref{sec:starting-heights} already induces a quadratic triangulation. Among these ten is Haase's polytope \cite[Problem~10]{OWRTriangulations}, whose eleven facet inequalities agree with those of \texttt{F.7D.026254}. Its three-dimensional image has $93$ lattice points. The remaining case, \texttt{F.7D.010348}, projects to a four-dimensional polytope with $85$ lattice points, subdivided by three hyperplanes. In this case, the height search of Section~\ref{sec:height-search}, beginning from the default starting height, reached cubic excess zero in seven moves. Our methods also quickly recover quadratic triangulations of the smooth reflexive polytopes of dimension at most seven that are covered by \cite{HPPS}.

\subsection{Quadratic triangulations in dimension eight}\label{sec:eight}

In dimension eight, we use the constructions of Section~\ref{sec:structural} to produce quadratic triangulations for all but $61{,}009$ of the $749{,}892$ polytopes. All of the remaining $61{,}009$, except $T(3,5)$, are settled by projection as in Section~\ref{sec:projection}, followed by a search for a quadratic triangulation of the projected polytope that refines its subdivision. Table~\ref{tab:constructions} records the methods used. We first try projections along coordinate directions, in the coordinates of the database \cite{PaffenholzFano}, then along edge directions at a vertex, and then along other directions satisfying the hypotheses of Proposition~\ref{prop:directions}. We did not search exhaustively for projections. The projected polytopes that we found were small enough for the searches of Section~\ref{sec:terminal}, so there was no need to look further.

For $61{,}006$ of these polytopes, the projected polytope has dimension at most four, with between $4$ and $320$ lattice points. We first compute one regular triangulation of its lattice points, using OSCAR \cite{OSCARBook,OSCAR} or polymake \cite{Polymake}, and check whether it is unimodular, flag, and a refinement of the subdivision. When this fails, we test whether the default starting height, or another height function of the form \eqref{eq:recipe-height}, induces such a triangulation.

The height search of Section~\ref{sec:height-search} settles the remaining $816$ of these cases. In $803$ of them, the projected polytope has dimension three, and the search, beginning from the default starting height, reached cubic excess zero in at most seven moves. In the other thirteen, it has dimension four, and the search succeeded beginning from the default starting height or from a random quadratic height. Two more polytopes project to dimension five, with $486$ and $745$ lattice points, and the height search succeeded on both, beginning from a random quadratic height.

\begin{table}[ht]
\centering
\begin{tabular}{lrr}
\toprule
Method & Dimension 8 & Dimension 9 \\
\midrule
Constructions of Section~\ref{sec:structural} & 688{,}883 & 7{,}430{,}924 \\
Projection to dimension at most four, then & & \\
\quad one regular triangulation & 3{,}526 & 20{,}365 \\
\quad the default starting height & 45{,}806 & 621{,}095 \\
\quad another height function of the form \eqref{eq:recipe-height} & 10{,}858 & 138{,}815 \\
\quad height search & 816 & 18{,}490 \\
Projection to dimension five & 2 & 21 \\
Projection to dimension six & 0 & 11 \\
Search without projection & 1 & 0 \\
\midrule
Total & 749{,}892 & 8{,}229{,}721 \\
\bottomrule
\end{tabular}
\par\nobreak\addvspace{\abovecaptionskip}
\caption{The methods used for the smooth reflexive polytopes of dimensions eight and nine. Each polytope is counted once.}
\label{tab:constructions}
\end{table}

\subsection{Constructing a quadratic triangulation of \texorpdfstring{$T(3,5)$}{T(3,5)}}
\label{sec:t53}

Since no projection of $T(3,5)$ passes the test of Section~\ref{sec:projection}, we search on all $3{,}391$ lattice points. There are $196{,}651$ nonempty quadratic fibers and $2{,}883{,}031$ nonempty cubic fibers, and testing whether a height function realizes a given graph entails $5{,}554{,}485$ comparisons \eqref{eq:pair-inequalities}. Moreover, by Proposition~\ref{prop:dicing}, the search cannot be restricted to graphs compatible with the facet dicing.

As for $T(3,4)$, we start from the edge graph of Berggren's unimodular triangulation \cite{BerggrenFraming}, which has cubic excess $11{,}949$. In two runs, with $k = 120$ and $k = 240$, the height search of Section~\ref{sec:height-search} reached cubic excess zero. 

Other runs stalled at positive cubic excess. In two of these, the cubic excess was already small, and we continued with Algorithm~\ref{alg:pair-search}. In the first, the height search stalled at cubic excess $80$. Algorithm~\ref{alg:nearby-flag} gave auxiliary graphs closer to $G_h$, and the search on pairs lowered the cubic excess to $54$, three times by the changes of Lemma~\ref{lem:component-transfer} (step P2) and otherwise by step P3. After further passes, the height search reached cubic excess five. There we found no auxiliary graph, and step P3 reached cubic excess zero after fifteen dependences had been found. In the second, the height search reached cubic excess five on its own, and step P3 finished in the same way.

The supplementary data record a minimum height graph of cubic excess zero for $T(3,5)$, together with an integral height function. It has $\Vol(T(3,5)) = 5{,}128{,}095$ maximal cliques, each spanning a unimodular simplex, and the height function satisfies \eqref{eq:lower-facet}, so its clique complex is a quadratic triangulation by Proposition~\ref{prop:certificate}.

A direct geometric construction of quadratic triangulations of $T(r,s)$ for arbitrary coprime $r$ and $s$ would explain these examples and avoid such extensive searches.

\subsection{Quadratic triangulations in dimension nine}\label{sec:nine}

In dimension nine, we use the constructions of Section~\ref{sec:structural}, together with the results in dimension at most eight, to produce quadratic triangulations for all but $798{,}797$ of the $8{,}229{,}721$ polytopes; for example, a quadratic triangulation of $T(3,5)$ gives one of $T(3,5)\times[-1,1]$. All of the others are settled by projection, as in dimension eight.

For $798{,}765$ of them, the projected polytope has dimension at most four.
The height search was used in $18{,}490$ of these cases; in a typical run, about $80\%$ of them reach cubic excess zero in a single move from the default starting height.
For the other $32$ polytopes, we found no projection below dimension five: $21$ reach dimension five and $11$ dimension six. One of the latter, \texttt{F.9D.f18.0141900}, projects to a polytope lattice equivalent to $T(3,4)$ with the trivial subdivision, so the triangulation of Section~\ref{sec:six-seven} applies. For the other $31$, the height search reduced the cubic excess to zero.

Projection is especially valuable in dimension nine, where some polytopes have more than $250{,}000$ lattice points, so that listing their quadratic and cubic fibers is impractical. For example, the polytope \texttt{F.9D.f14.0035044} has $265{,}969$ lattice points, and six successive projections reduce it to a three-dimensional polytope with $123$ lattice points.

\subsection{Proof of Theorem~\ref{thm:main}}\label{sec:proof-main}

We argue by induction on dimension. Smooth reflexive polytopes of dimension at most seven have quadratic triangulations by \cite[Table~3.1]{HPPS}, apart from the eighteen polytopes of Section~\ref{sec:six-seven}. For each of these eighteen, and for each polytope of dimension eight or nine in the classification \cite{PaffenholzFano}, as counted in Table~\ref{tab:constructions}, the supplementary data record a certificate of one of three kinds, and we have checked each certificate in exact arithmetic.

A structural certificate records one of the constructions of Section~\ref{sec:structural}. The type $A$ construction gives a quadratic triangulation of $P$ directly. The others produce one from quadratic triangulations of the factors of $P$ or of the base of a chimney, which exist by induction or are otherwise known. A projection certificate records a sequence of projections starting from $P$ that satisfy the hypotheses of Theorem~\ref{thm:lifting}, together with a quadratic triangulation of the last polytope in the sequence that refines its subdivision, verified as in Proposition~\ref{prop:certificate}. Repeated application of Theorem~\ref{thm:lifting} then gives a quadratic triangulation of $P$. A direct certificate, which we use for $T(3,4)$ and $T(3,5)$, records a graph and an integral height function satisfying the hypotheses of Proposition~\ref{prop:certificate}. In each case, $P$ therefore has a quadratic triangulation. \qed

\section{Computations in dimension ten}\label{sec:ten}

In this section, we classify the smooth reflexive polytopes of dimension ten and prove Theorem~\ref{thm:ten}. As in dimensions eight and nine, the constructions of Section~\ref{sec:structural} and the projections of Section~\ref{sec:projection}, followed by the searches of Section~\ref{sec:terminal}, give quadratic triangulations for all but fourteen of these polytopes. Three of the fourteen are flow polytopes, for which we use explicit height functions in Section~\ref{sec:flow-polytopes}. For the other \numopen{}, we construct regular unimodular triangulations and show that the associated toric ideals are generated by quadrics.

\subsection{Classification}\label{sec:classification}

A \emph{smooth Fano polytope} is a lattice polytope with the origin in its interior such that the vertices of each facet form a basis of the lattice. These are the polars of the smooth reflexive polytopes with the origin in their interiors, and the algorithm of \O bro \cite{Oebro} classifies them in any given dimension. The sum of the vertices of a smooth Fano polytope lies in the cone over some facet. In the coordinates given by such a facet and an ordering of its vertices, all vertices of the polytope lie in a finite set that depends only on the dimension. The algorithm represents each isomorphism class by the least of the resulting sets of vertices, in an order induced by a total order on the lattice points. It builds these sets one vertex at a time, in increasing order, and discards a set that fails certain necessary conditions. A polytope is listed exactly when its set of vertices is the least one for its isomorphism class, so each class is listed once.

Instead of testing every element of the finite set, our implementation finds the candidates for the next vertex one coordinate at a time, using the linear inequalities imposed on every later vertex by the facets already determined. In dimension ten, it examines about $3.5 \times 10^{10}$ sets of vertices and gives the following classification.

\begin{proposition}\label{prop:classification}
There are exactly $94{,}938{,}790$ smooth reflexive polytopes of dimension ten, up to lattice isomorphism.
\end{proposition}

The same implementation reproduces the classification \cite{PaffenholzFano} in dimensions seven through nine and the known number of polytopes in each smaller dimension. In dimension ten, we made three partial checks. First, for each $k \leq 15$, an independent implementation of the algorithm finds the same number of polytopes with $k$ facets, $2{,}863{,}468$ in all. Second, our list contains eleven polytopes with twenty-eight facets, one with twenty-nine, and one with thirty, as in the classification of Assarf, Joswig, and Paffenholz \cite{AJP}. Third, each smooth reflexive polytope has a unique finest decomposition as a product, so the numbers of polytopes in dimension at most nine determine the number of nontrivial products in dimension ten. This number is $12{,}534{,}784$, as in our list.

We refer to a polytope in our list by its position, as in \texttt{F.10D.00129.003684}. The order of the list depends on how the computation is divided, so the supplementary data include the list, as well as the program that produces it.

\subsection{Quadratic triangulations in dimension ten}\label{sec:ten-projection}

In dimension ten, we use the constructions of Section~\ref{sec:structural}, together with the results in dimension at most nine, to produce quadratic triangulations for all but $6{,}187{,}432$ of the $94{,}938{,}790$ polytopes. We treat nearly all of the others by projection, as in dimensions eight and nine. We first try projections along the edge directions at one vertex, and then along other directions, including the edge directions at other vertices. Table~\ref{tab:ten} records the methods used.

\begin{table}[ht]
\centering
\begin{tabular}{lr}
\toprule
Method & Dimension 10 \\
\midrule
Constructions of Section~\ref{sec:structural} & 88{,}751{,}358 \\
Projection to dimension at most four, then & \\
\quad the default starting height & 5{,}586{,}589 \\
\quad height search & 600{,}396 \\
\quad a quadratic triangulation already found & 10 \\
Projection to dimension five & 319 \\
Projection to dimension six or seven & 104 \\
Explicit height function without projection & 3 \\
No quadratic triangulation found & 11 \\
\midrule
Total & 94{,}938{,}790 \\
\bottomrule
\end{tabular}
\par\nobreak\addvspace{\abovecaptionskip}
\caption{The methods used for the smooth reflexive polytopes of dimension ten. Each polytope is counted once.}
\label{tab:ten}
\end{table}

For $6{,}186{,}995$ of these polytopes, the projected polytope has dimension at most four. Unlike in dimensions eight and nine, we test only the default starting height before the height search. This height induces a quadratic triangulation refining the subdivision in about $90\%$ of these cases, and the height search settles all but ten of the others. In those ten cases, the projected polytope is lattice equivalent to one already treated, and the known quadratic triangulation of that polytope refines the subdivision. The same is true for about ninety of the polytopes that project to dimension five or six.

After short height searches, $158$ polytopes remained; the counts in Table~\ref{tab:ten} include those settled later. Longer searches settled most of the $158$. 
For some of these, we also searched one or two steps earlier in the sequence of projections, where the polytope may be subdivided by fewer hyperplanes. For example, \texttt{F.10D.00278.026268} projects to a four-dimensional polytope subdivided by seven hyperplanes, on which the height search stalled at cubic excess one. On the preceding polytope in the sequence, which has dimension five and is subdivided by two hyperplanes, the search reached cubic excess zero.
For the others, we combined height searches from many starting heights with the search on pairs in Algorithm~\ref{alg:pair-search}. Some runs stalled with all of their cubic excess in a few cubic fibers. We then let the cubic excess rise well beyond the bound in Algorithm~\ref{alg:height-search}, until each of these fibers had a unique standard monomial, and continued the search among graphs with this property. These searches left only the three flow polytopes of Section~\ref{sec:flow-polytopes} and the \numopen{} polytopes of Section~\ref{sec:remaining}.

\subsection{Quadratic generation}\label{sec:quadratic-generation}

We now explain how to prove that the toric ideal of a lattice polytope is generated by quadrics when no quadratic triangulation is known. We need this for the \numopen{} remaining polytopes. We cut by hyperplanes and project chimneys to their bases, as in Section~\ref{sec:structural}, until only lattice intervals remain.

\begin{lemma}\label{lem:cut}
Suppose that a hyperplane cuts a lattice polytope $P$ into two lattice polytopes. If both have the integer decomposition property and toric ideals generated by quadrics, then so does $P$.
\end{lemma}

\begin{proof}
For every $d \geq 1$, each lattice point in $dP$ lies in $dP'$ for one of the two polytopes $P'$, so $P$ has the integer decomposition property. The two polytopes are the maximal cells of a regular subdivision of $P$. The minimal sets of lattice points in $P$ that are not contained in a cell are the pairs that lie strictly on opposite sides of the hyperplane. Since the cells have the integer decomposition property, \cite[Lemma~2.20(1)]{HPPS} shows that the toric ideal $I_P$ is generated by the toric ideals of the two polytopes together with one quadric for each such pair. Hence $I_P$ is generated by quadrics.
\end{proof}

The next lemma is the analog of \cite[Theorem~2.8]{HPPS} for quadratic generation.

\begin{lemma}\label{lem:chimney-quadrics}
Let $P$ be a chimney over a lattice polytope $Q$. If $Q$ has the integer decomposition property and a toric ideal generated by quadrics, then so does $P$.
\end{lemma}

\begin{proof}
With notation as in Section~\ref{sec:structural}, the lattice points in $P$ are the pairs $(a, t)$, where $a$ is a lattice point in $Q$ and $t$ is an integer with $\ell(a) \leq t \leq \ell'(a)$. Let $(b, s)$ be a lattice point in $dP$, for some $d \geq 1$. Since $Q$ has the integer decomposition property, $b = a_1 + \cdots + a_d$ for some lattice points $a_i$ in $Q$. Since $\ell$ and $\ell'$ are affine, $\sum_i \ell(a_i) \leq s \leq \sum_i \ell'(a_i)$, so $s = t_1 + \cdots + t_d$ for some integers $t_i$ with $\ell(a_i) \leq t_i \leq \ell'(a_i)$. Hence $P$ has the integer decomposition property.

Recall that a toric ideal is generated by quadrics if and only if any two monomials in the same fiber can be connected by repeatedly replacing a quadratic divisor by another monomial in the same quadratic fiber. Indeed, the ideal is spanned by the differences of monomials in the same fiber, and the ideal generated by its quadrics is spanned by the differences of monomials that can be connected in this way. Consider two monomials in the degree $d$ fiber over $(b, s)$. Since $I_Q$ is generated by quadrics, their projections to $Q$ can be connected. If $a_1 + a_2 = u + v$ for lattice points $u$ and $v$ in $Q$, then $\ell(a_1) + \ell(a_2) = \ell(u) + \ell(v)$, and likewise for $\ell'$, so the replacement of $x_{a_1} x_{a_2}$ by $x_u x_v$ lifts to $P$, as in the previous paragraph. We may therefore assume that both monomials have the same projection $x_{a_1} \cdots x_{a_d}$, with last coordinates $t_1, \ldots, t_d$ and $t_1', \ldots, t_d'$, respectively. If these are not equal, then $t_i > t_i'$ and $t_j < t_j'$ for some $i$ and $j$, since both sum to $s$. Replacing $t_i$ and $t_j$ by $t_i - 1$ and $t_j + 1$ keeps both points in $P$, and finitely many such replacements connect the two monomials.
\end{proof}

A lattice interval is a chimney over a point, so it has both properties. To prove that a lattice polytope $P$ has them, it therefore suffices to reduce $P$ to lattice intervals by repeatedly cutting a polytope into two lattice polytopes or projecting a chimney to its base. This does not give a triangulation of $P$, since triangulations of the two polytopes from a cut need not agree where they meet. The supplementary data include such a reduction for each of the \numopen{} polytopes of Section~\ref{sec:remaining}.

Quadratic generation also gives another way to verify a quadratic triangulation, which we use for \texttt{F.10D.00217.020038}. Three successive projections, each from a chimney to its base, reduce it to a smooth polytope $Q$ of dimension seven. The height search on $Q$ reached cubic excess zero, and reducing $Q$ to lattice intervals as above shows that $I_Q$ is generated by quadrics. Hence $Q$ has a quadratic triangulation by Proposition~\ref{prop:smooth-zero-excess}, and so does the original polytope by Theorem~\ref{thm:lifting}. The supplementary data record the projections, the reduction of $Q$ to intervals, and the height function.

\subsection{Three flow polytopes}\label{sec:flow-polytopes}

The polytopes \texttt{F.10D.00002.049186}, \texttt{F.10D.00129.003678}, and \texttt{F.10D.00129.003684} are flow polytopes. The first consists of the nonnegative real $3 \times 6$ matrices with row sums $8$ and column sums $(6, 3, 3, 3, 3, 6)$ whose entries in the first and last columns are at most $3$. The other two consist of nonnegative real $3 \times 5$ matrices with column sums $3$. In the second polytope all three row sums are at least $4$. In the third we impose this condition only on the first two rows.

For each of the three polytopes $P$, the supplementary data give a height function $h$ with $e(G_h) = 0$. By a theorem of Domokos and Jo\'o \cite[Theorem~1.1]{DJ}, $I_P$ is generated in degrees at most three. By Lemma~\ref{lem:zero-excess-consistent}, each nonempty cubic fiber contains a unique standard monomial for $G_h$. Every other monomial in the fiber has a nonstandard quadratic divisor. Replacing this divisor by the monomial of minimum height in its quadratic fiber lowers the height. Since the cubic fiber is finite, repeated replacements lead to the unique standard monomial. Thus the cubics in $I_P$ are generated by the quadrics, so $h$ induces a quadratic triangulation by Proposition~\ref{prop:smooth-zero-excess}.

The largest of the three polytopes, \texttt{F.10D.00129.003684}, has $49{,}878$ lattice points and normalized volume $3{,}196{,}179{,}659$. There is one standard cubic monomial for each vertex of $G_h$, two for each edge, and one for each triangle, for a total of
\[
49{,}878 + 2 \cdot 8{,}290{,}258 + 225{,}436{,}251 = 242{,}066{,}645.
\]
We checked that these monomials lie in distinct cubic fibers, so $e(G_h) = 0$.

\subsection{The remaining polytopes}\label{sec:remaining}

We have not found quadratic triangulations for the following \numopen{} polytopes:
\begin{center}
\begin{tabular}{@{}l@{\qquad}l@{\qquad}l@{}}
\texttt{F.10D.00063.078375} & \texttt{F.10D.00076.053341} & \texttt{F.10D.00103.085994} \\
\texttt{F.10D.00104.012723} & \texttt{F.10D.00138.059697} & \texttt{F.10D.00154.091933} \\
\texttt{F.10D.00244.083764} & \texttt{F.10D.00245.099496} & \texttt{F.10D.00249.052873} \\
\texttt{F.10D.00454.071114} & \texttt{F.10D.00519.017605} &
\end{tabular}
\end{center}
By Section~\ref{sec:quadratic-generation}, their toric ideals are generated by quadrics. We now construct regular unimodular triangulations of these polytopes.

Let $P$ be one of the \numopen{} polytopes. 
If $P$ is a chimney, we replace it by its base, as in Section~\ref{sec:structural}. We repeat this until the polytope is no longer a chimney, and obtain a polytope $Q$ of dimension six, seven, or eight, with normalized volume between $262{,}599$ and $10{,}868{,}191$. A regular unimodular triangulation of $Q$ gives one of $P$ \cite[Theorem~2.8]{HPPS}. The facet dicing of $Q$ from Section~\ref{sec:three-polytopes} has a nonlattice vertex in every case. We therefore choose some of the facets, as in the proof of \cite[Theorem~3.24]{HPPS}, so that the hyperplanes of the dicing parallel to these facets cut out a lattice subdivision $\Sigma$ of $Q$. We then find a height function of the form \eqref{eq:recipe-height} that induces a unimodular triangulation of $Q$ refining $\Sigma$.

The supplementary data record the projections, the chosen facets, and an integral height function in each case. To verify the triangulation, we list its maximal simplices in each cell of $\Sigma$ and check that they are unimodular and that the inequalities \eqref{eq:lower-facet} hold at the lattice points in the cell. We also check that the coefficients $c_j$ are large enough for the inequalities to hold at the other lattice points in $Q$. There are $\Vol(Q)$ of these simplices, so they form a regular unimodular triangulation of $Q$, as in the proof of Proposition~\ref{prop:certificate}.

\subsection{Proof of Theorem~\ref{thm:ten}}\label{sec:proof-ten}

By Proposition~\ref{prop:classification}, every smooth reflexive polytope of dimension ten is lattice equivalent to one of those counted in Table~\ref{tab:ten}. For the polytopes covered by the constructions of Section~\ref{sec:structural}, the supplementary data include the construction and the program that finds it. For each of the other polytopes, the supplementary data include a projection certificate, as in Section~\ref{sec:proof-main}, or the data described in Sections~\ref{sec:quadratic-generation}--\ref{sec:remaining}. We have checked each of these in exact arithmetic.

Together with Theorem~\ref{thm:main}, these data give quadratic triangulations of all but \numopen{} of the polytopes. A quadratic triangulation is regular and unimodular, and it gives a quadratic Gr\"obner basis of the associated toric ideal, so this ideal is generated by quadrics. For the other \numopen{}, the theorem is proved in Section~\ref{sec:remaining}. \qed

\end{document}